\documentclass[11pt,a4paper]{article}
\usepackage[margin=2.5cm]{geometry}
\usepackage{amsmath}
\usepackage{amssymb}
\usepackage{amsthm}
\usepackage{amsfonts}
\usepackage[T1]{fontenc}
\usepackage{graphicx}
\usepackage{enumerate}
\usepackage{mathrsfs}
\usepackage{bbm}
\usepackage{ stmaryrd }
\usepackage{todonotes}
\usepackage{hyperref}
\usepackage{authblk}
\usepackage{xcolor}
\usepackage{nicematrix}
\usepackage{tikz}
\usepackage{tikz-cd}

\usepackage[mathlines]{lineno}

\newtheorem{thm}{Theorem}[section]

\newtheorem{cor}[thm]{Corollary}
\newtheorem{lem}[thm]{Lemma}
\newtheorem{prop}[thm]{Proposition}

\theoremstyle{definition}

\newtheorem{rem}[thm]{Remark}

\DeclareMathOperator{\supp}{supp} 
\DeclareMathOperator{\sign}{sign}

\DeclareMathOperator{\conv}{conv}

\newcommand{\eps}{\varepsilon}

\newcommand{\R}{\mathbb R}

\newcommand{\Q}{\mathbb Q}

\newcommand{\bB}{\mathbb B}

\newcommand{\id}{\mathbbm 1}               

\newcommand{\cA}{{\mathcal{A}}}
\newcommand{\cB}{\mathcal{B}}
\newcommand{\cC}{\mathcal{C}}
\newcommand{\cD}{{\mathcal{D}}}
\newcommand{\cE}{{\mathcal{E}}}

\newcommand{\cM}{{\mathcal{M}}}

\newcommand{\cS}{{\mathcal{S}}}
\newcommand{\cT}{{\mathcal{T}}}

\newcommand{\cV}{{\mathcal{V}}}

\renewcommand{\d}{\mathrm{d}}

\renewcommand{\P}{{ \mathbb{P}}}
\newcommand{\E}{{ \mathbb{E}}}

\DeclareMathOperator{\Int}{int}
\newcommand{\indep}{\mathrel{\perp\!\!\!\perp}}
\newcommand{\eqd}{\stackrel{\mathrm d}{=}}

\newcommand{\ip}[1]{\langle #1 \rangle} 
\newcommand{\del}{\partial} 

\newcommand{\A}{\mathsf{A}}
\newcommand{\BP}{\mathsf{BP}}

\newcommand{\bS}{\mathbb{S}}

\newcommand{\bx}{\mathbf{x}}
\newcommand{\bu}{\mathbf{u}}
\newcommand{\bU}{\mathbf{U}}
\newcommand{\bv}{\mathbf{v}}

\newcommand{\simp}{\Delta} 

\begin{document}
\title{Blaschke--Petkantschin formulas for bounding hypersurfaces}
\author{Daniel Rosen\footnote{Technische Universit\"at Dortmund, Germany; e-mail:
		\nolinkurl{daniel.rosen@math.tu-dortmund.de}}}

\maketitle

\begin{abstract}
We extend the spherical Blaschke–Petkantschin formula from Euclidean spheres to homothets of a fixed \(C^1\) hypersurface \(\Sigma\) bounding a compact full-dimensional submanifold \(K\subset\mathbb R^d\). Our main results are an unoriented formula accounting for the possible nonuniqueness of these generalized circumspheres and a multiplicity-free oriented formula. The latter rests on a mapping degree computation showing that the algebraic number of generalized circumspheres passing through almost every \((d+1)\)-tuple of points equals the Euler characteristic of \(K\). We present applications to Poisson–Delaunay simplices in Minkowski norms, containment of random circumballs, and mass partitions by bounding hypersurfaces, including the common supporting hypersurface problem.\\

	
\end{abstract}


\section{Introduction and statement of results}\label{sec:intro}

\subsection{Background and motivation}\label{sec:background}

Blaschke--Petkantschin formulas are classical integral-geometric
transformation formulas, which decompose integration over tuples of
points in Euclidean space along lower-dimensional geometric
objects determined by such tuples. These formulas are a fundamental tool in integral and stochastic geometry with wide-ranging applications; see, for example,
\cite{SW,KabluchkoSteigenbergerThaele2026} and references therein.

The best-known are \emph{affine} Blaschke–Petkantschin formulas, which decompose integration over $(\R^d)^{k+1}$ into
integration over affine $k$-flats and tuples within them. These affine formulas and their linear variants have numerous applications, including in
stochastic geometry
\cite{HugReitzner,LautensackZuyev,KabluchkoTemesvariThaele,DareKiderlenThale},
convex geometry and geometric analysis
\cite{Ludwig,DannPaourisPivovarov,Rubin,MilmanYehudayoff,Qin},
and integral geometry and stereology
\cite{GardnerVedelJensenVolcic,Kotzer,DareKiderlen}.

A spherical version of the Blaschke--Petkantschin formulas provides an analogous decomposition along circumspheres. More precisely, almost every tuple of $d+1$ points in $\R^d$ determines a unique Euclidean sphere. Integration over such tuples can therefore be expressed in terms of the center and radius of this sphere and the positions of the points on the sphere, leading to the following spherical Blaschke--Petkantschin formula (see, e.g., \cite{SW,Nikitenko2019} and references therein) for non-negative measurable functions $f:(\R^d)^{d+1} \to \R$:
\begin{equation}\label{eq:Euclidean-BP}
		\begin{aligned}
			\int_{(\R^d)^{d+1}}&f(\bx) \,\d\bx 
			=  d!\int_{\R^d}\int_0^\infty \int_{(\bS^{d-1})^{d+1}}f(z+\rho \bu) |\cD(\bu)|\rho^{d^2-1}\,\sigma^{d+1}(\d \bu)\,\d\rho\,\d z.
		\end{aligned}
\end{equation}
Let us clarify the notation used above, which we use throughout this paper. We abbreviate $\bx := (x_0,\ldots,x_d) \in (\R^d)^{d+1}$ and similarly $\bu= (u_0, \ldots, u_d) \in (\bS^{d-1})^{d+1} $; we slightly abuse notation by writing
\[
z+\rho\bu = (z+\rho u_0, \ldots, z+\rho u_d).
\]
By $\d \bx$ we denote the $(d+1)$-fold  power of Lebesgue measure on $\R^d$ and by $\sigma$ the standard surface measure on $\bS^{d-1}$. Finally, $\cD(\bu)$ denotes the oriented volume of the simplex spanned by the component vectors of the tuple $\bu$ (see \eqref{eq:Delta_d} below).
Spherical Blaschke--Petkantschin formulas have found applications
in, e.g., stochastic geometry
\cite{Affentranger1989,EdelsbrunnerNikitenkoReitzner2017,CalkaChapronEnriquez2021}
and in random topology \cite{Bobrowski2022,ReaniBobrowski2026}.

The goal of the present note is to extend \eqref{eq:Euclidean-BP} by replacing Euclidean spheres with general bounding hypersurfaces, that is, (positive) homothets of the boundary of a fixed compact submanifold of full dimension. A notable special case is the boundary of a $C^1$ convex body, not necessarily symmetric. A new difficulty in this setting is that generalized `circumspheres' need not be unique, even in the convex case. We therefore prove two variants of the Blaschke--Petkantschin formula: Theorem \ref{thm:BP_general} accounts for circumsphere multiplicity, while Theorem \ref{thm:BP_oriented} gives a multiplicity-free identity using oriented volumes.

This problem arose, somewhat unexpectedly, in joint work with I. Veselić on control of the heat equation from random Poisson sensor sets
\cite{RosenVeselic2025}. A crucial property of the random sensor set is \emph{thickness}. The relevant thickness estimates in our model depend on the $\ell_\infty$ inradius of the complement of the Poisson points inside the domain. We estimate the latter using the Euclidean spherical Blaschke--Petkantschin formula, which naturally controls the Euclidean inradius. This discrepancy leads to nonoptimal control cost estimates, which can be sharpened by a formula for $\ell_\infty$ spheres. Since the cube is nonsmooth, we approach it through the smooth
$\ell_p$ balls as $p\to\infty$ (see Section~\ref{sec:angular}). 


In Section~\ref{sec:BP-normed} we state the generalized Blaschke--Petkantschin formulas, and in Section~\ref{sec:angular} study the angular factor. Sections~\ref{sec:Delaunay}, \ref{sec:containment} and~\ref{sec:mass-partitions} give three applications.
The proofs occupy Sections~\ref{sec:proof-BP} and~\ref{sec:proof-rest}.

\subsection{Blaschke--Petkantschin formulas for bounding hypersurfaces}\label{sec:BP-normed}

Throughout this paper we assume that $d\geq 2$. Let ${\Sigma} \subset \R^d$ be a closed (i.e., compact and boundaryless) $C^1$ hypersurface. As a consequence of the Jordan-Brouwer theorem, $\Sigma$ is the boundary of a unique compact $d$-dimensional submanifold $K \subset \R^d$. We therefore call ${\Sigma}$ a \emph{smooth bounding hypersurface}.
 Our `generalized spheres' will be (positive) homothets of ${\Sigma}$, i.e. any set of the form ${\Sigma}(z,\rho):=z+\rho {\Sigma}$, where $z\in\R^d$ and $\rho>0$ (throughout this paper, homothets are always understood as positive homothets). Our main applications are to convex spheres, i.e., the case of convex $K$, but our results extend without effort to the more general case.%

{A} \({\Sigma}\)-homothet through \(x_0,\ldots,x_d\) is called a \emph{${\Sigma}$-circumsurface} of \( \bx=(x_0,\ldots,x_d)\), or \emph{$K$-circumsphere} when $K$ is convex. As proven by Gromov \cite{Gromov1969}, if $K$ has non-zero Euler characteristic, $\chi(K) \neq 0$, every affinely independent $(d+1)$-tuple admits a ${\Sigma}$-circumsurface. In particular, this is the case for convex $K$, cf. \cite{KramerNemeth1975,Makeev1990}. 

An important difference from the Euclidean case is that ${\Sigma}$-circumsurfaces are not necessarily unique. This is already the case for convex $K$ if $d \geq 3$; for a strictly convex planar $K$, circumspheres are unique, see \cite{IckingKleinLeMa1995}. In fact, if $d\geq 3$, uniqueness for every affinely independent tuple characterizes ellipsoids among convex bodies \cite[Lemma~24]{Le1997} (more generally, the same is asserted, without proof, for general domains in \cite{Gromov1969}).  By Remark  \ref{rem:circumsphere_exist} below, for a.e. $\bx$ the number of ${\Sigma}$-circumsurfaces is finite and congruent to $\chi(K)$ modulo 2.

For a tuple
$\bx\in(\R^d)^{d+1}$, we denote its set of ${\Sigma}$-circumsurfaces (parametrized by translation and scale parameters)
and their number by
\[
{\cS_\Sigma}(\bx):=
\{(z,\rho)\in\R^d\times(0,\infty):\bx\subset {\Sigma}(z,\rho)\} \quad\text{and} \quad {N_\Sigma}(\bx):=\#{\cS_\Sigma}(\bx).
\]
Define the oriented simplex volume of a tuple $\bx= (x_0,\ldots, x_d)$ as
 \begin{equation}\label{eq:Delta_d}
 \cD(\bx) 
 ={1 \over d!} \det \begin{pmatrix}  1 & \cdots & 1 \\  x_0 & \cdots & x_d   \end{pmatrix},
 \end{equation}
 so that $|\cD(\bx)|$ computes the Lebesgue measure of the simplex spanned by $\bx$. 
 
 Denote by ${\sigma_\Sigma}$ the Euclidean surface measure on ${\Sigma}$  and by ${n_\Sigma}(u)$ the Euclidean outer unit normal at $u\in {\Sigma}$.  Set
 \begin{equation}\label{eq:Theta-def}
 {\theta_\Sigma}(u) = \ip{{n_\Sigma}(u),u}.
 \end{equation}
For tuples $\bu \in {\Sigma^{d+1}}$ we define
\begin{equation}\label{eq:A_K}
{\cA_\Sigma} (\bu) =  {1 \over d!}\det 
\begin{pmatrix}
{\theta_\Sigma}(u_0) & \cdots & {\theta_\Sigma}(u_d) \\
{n_\Sigma}(u_0) & \cdots & {n_\Sigma}(u_d) 
\end{pmatrix}
\end{equation}

Our first main result gives a Blaschke--Petkantschin formula that sums over all ${\Sigma}$-circumsurfaces of each tuple, allowing the integrand to depend on the chosen circumsurface.

\begin{thm}\label{thm:BP_general} Let ${\Sigma} = \del K \subset \R^d$ be a smooth bounding hypersurface. Then for any non-negative measurable function
	\(
	f :  (0,\infty) \times \R^d \times {\Sigma^{d+1}} \to \R
	\)
	one has
\begin{equation*}
	\int_{{(\R^d)}^{d+1}} \sum_{(z,\rho) \in  {\cS_\Sigma}(\bx)} f\left(\rho,z,{\bx-z\over\rho}\right) \,\d \bx
	= d!\int_{\R^d}\int_0^\infty \int_{{\Sigma^{d+1}}} f(\rho,z, \bu ) \rho^{d^2-1} \left\vert {\cA_\Sigma}(\bu)  \right\vert \, {\sigma_\Sigma^{d+1}}(\d \bu)\,\d \rho \,\d z.
\end{equation*}
\end{thm}


Applying Theorem~\ref{thm:BP_general} to $g(\rho,z,\bu)=f(z+\rho\bu)$ gives
the following analogue of \eqref{eq:Euclidean-BP}.

\begin{cor}\label{cor:BP-tuples-functions}
 Let ${\Sigma} = \del K \subset \R^d$ be a smooth bounding hypersurface. Then for any non-negative measurable function $f:(\R^d)^{d+1} \to \R$ one has
\begin{equation*}
		\int_{{(\R^d)}^{d+1}} f\left(\bx\right) {N_\Sigma}(\bx) \,\d \bx 
		= d!\int_{\R^d}\int_0^\infty \int_{{\Sigma^{d+1}}} f(z+\rho \bu ) \rho^{d^2-1} \left\vert {\cA_\Sigma}(\bu)  \right\vert \, {\sigma_\Sigma^{d+1}}(\d \bu)\,\d \rho \,\d z.
\end{equation*}
\end{cor}

\begin{rem}
	If $\Sigma$ is the Euclidean sphere, ${N_\Sigma}=1$ a.e. and the formula
	reduces to \eqref{eq:Euclidean-BP}. 
\end{rem}


In applications, integrands often depend on (the translation and scale parameters of) the ${\Sigma}$-circumsurface, but not on the arrangement of the tuple along the circumsurface. For these, Theorem \ref{thm:BP_general} gives the following.

\begin{cor}\label{cor:BP-sphere-functions}
	Let ${\Sigma} = \del K \subset \R^d$ be a smooth bounding hypersurface. For every  non-negative measurable function $f:\R^d\times(0,\infty)\to \R$,
	\begin{equation*}
		\int_{(\R^d)^{d+1}}
		\sum_{(z,\rho)\in{\cS_\Sigma}(\bx)}f(z,\rho)\,\d\bx
		={\A}(K)\int_{\R^d}\int_0^\infty
		f(z,\rho)\,\rho^{d^2-1}\,\d\rho\,\d z,
	\end{equation*}
	where the angular {factor} ${\A}(K)$ is given by
	\begin{equation}\label{eq:angular-constant}
		{\A}(K)=d!\int_{{\Sigma^{d+1}}}
		\vert {\cA_\Sigma}(\bu)\vert
		\,{\sigma_\Sigma^{d+1}}(\d\bu).
	\end{equation}
\end{cor}
\noindent We discuss some properties of the {factor} ${\A}(K)$ for convex bodies $K$ in Section \ref{sec:angular} below.

Our second main result gives a multiplicity-free Blaschke--Petkantschin formula by assigning signs to \({\Sigma}\)-circumsurfaces. For a tuple $\bu \in {\Sigma^{d+1}}$, set
\begin{equation}\label{eq:eps-K}
	{\varepsilon_\Sigma}(\bu)
	:= \sign\!\bigl(\cD(\bu){\cA_\Sigma}(\bu)\bigr),
\end{equation}
with the convention $\sign(0)=0$. Observe that \({\varepsilon_\Sigma}\) is symmetric in $u_0,\ldots,u_d$.

\begin{thm}\label{thm:BP_oriented}
	Let ${\Sigma} = \del K \subset \R^d$ be a smooth bounding hypersurface. Then for any function
		\(
		f : (\R^d)^{d+1} \to \R
		\)
		one has, whenever both integrands are integrable,
	\[
	\chi(K)\int_{(\R^d)^{d+1}} f(\bx)\,\d\bx
	=
	d!\int_{\R^d}\int_0^\infty\int_{{\Sigma^{d+1}}}
	f(z+\rho\bu)\,{\varepsilon_\Sigma}(\bu)\,
	|{\cA_\Sigma}(\bu)|\,\rho^{d^2-1}
	\,{\sigma_\Sigma^{d+1}}(\d\bu)\,\d\rho\,\d z,
	\]
	where $\chi(K)$ denotes the Euler characteristic of $K$.
\end{thm}
In particular, for convex $K$, $\chi(K)=1$ and Theorem \ref{thm:BP_oriented} gives an oriented analogue of \eqref{eq:Euclidean-BP}.
\begin{rem}
	By Corollary \ref{cor:BP-tuples-functions} applied to $|f|$, integrability of the right-hand side is equivalent to $f{N_\Sigma}\in L^1((\R^d)^{d+1})$.
	In particular, if ${N_\Sigma}$ is essentially bounded, Theorem \ref{thm:BP_oriented} applies to 
	every $f\in L^1((\R^d)^{d+1})$. This is the case for $\ell_p$ balls
	for integer $p\geq 2$, by B\'ezout's theorem, see \cite[p.~178]{Le1996}  (more generally, the same holds for rational $p>1$ by clearing
	denominators).
\end{rem}
 
 The next lemma shows that for strictly convex $K \subset \R^2$, ${\eps_\Sigma} \equiv 1$ almost everywhere. Since moreover ${N_\Sigma}=1$ a.e. in this case, Theorem \ref{thm:BP_oriented} coincides with Corollary \ref{cor:BP-tuples-functions}.
 \begin{lem}\label{lem:planar_sisgns} 
 	Let $K \subset \R^2$ be planar $C^1$ convex body. Then for any $\bu \in {\Sigma^3}$, \(\cD(\bu) {\cA_\Sigma}(\bu) \geq 0.\) Moreover, if $K$ is strictly convex and the points $u_0, u_1, u_2$ are distinct, the inequality is strict.
 \end{lem}
  
The topological fact underlying Theorem \ref{thm:BP_oriented} is our computation of the mapping degree (see Section \ref{sec:degree}) of the \emph{Blaschke--Petkantschin map}
\[
\BP_\Sigma : \cM_\Sigma= (0,\infty) \times \R^d \times \Sigma^{d+1} \to (\R^d)^{d+1}, \quad (\rho,z,  \bu) \mapsto z+\rho \bu.
\]
In Proposition \ref{prop:proper} below we show that 
this map has degree $\pm \chi(K)$ on positively, resp. negatively, oriented tuples.
This computation can be turned to the \emph{algebraic count} of ${\Sigma}$-circumsurfaces of a tuple $\bx$: By Remark~\ref{rem:circumsphere_exist} below, for almost every $\bx$, this count gives
\[
\sum_{(z,\rho)\in{\cS_\Sigma}(\bx)}
{\eps_\Sigma}\left({(\bx-z)/\rho}\right)=\chi(K).
\]
In particular, the algebraic count of \emph{convex} circumspheres is $1$. This was computed, up to sign conventions, by L\^e \cite{Le1996} for $\ell_p$ balls with even $p$, and the identity above answers his question (2) for more general convex spheres. It is already implicit in \cite{Gromov1969}, cf. \cite{Makeev1990} for the convex case.

\begin{rem}
	Our degree computation admits a geometric reformulation in terms of the \emph{pose map} of Cantarella, Denne and McCleary \cite{CDM}. For a fixed $\bx$ with $\cD( \bx)>0$ and a $C^\infty$ hypersurface $\Sigma \subset \R^d$, their construction gives the space of inscribed simplices in $\Sigma$ similar to $\bx$,
	\[
	M_{\bx}(\Sigma):=
	\{\bu\in \Sigma^{d+1}:z+\rho \bu=R\bx,\;
	z\in\R^d,\ \rho>0,\ R\in SO(d)\},
	\]
	equipped with the \emph{pose map} $ps:M_{\bx}(\Sigma)\to SO(d)$, $\bu \mapsto R$. They show that this is generically a smooth oriented manifold of dimension $\binom{d}{2}$, and compute, for a generic smoothly embedded sphere isotopic to the standard one, $\deg (ps)=1$ \cite[Corollary~5.6]{CDM}. 
	
	 The pose map is closely related to $\BP_\Sigma$; namely, they fit into the pullback diagram
\[
\begin{tikzcd}
	M_{\bx}(\Sigma) \arrow[r,"j"] \arrow[d,"ps"']
	& \cM_\Sigma \arrow[d,"\BP_\Sigma"] \\
	SO(d) \arrow[r,"i"'] & (\R^d)^{d+1}
\end{tikzcd}
\qquad
\begin{aligned}
	i&:R\mapsto R\bx,\\
	j&:\bu \mapsto (\rho,z,\bu).
\end{aligned}
\]
The machinery of \cite[Section~3, Step~3]{CDM} implies that the embedding $i$ is generically transversal to $\BP_\Sigma$, and from this we can compute, using Proposition \ref{prop:proper} below, the pose degree for a generic $C^\infty$ bounding hypersurface: $\deg (ps )= \chi(K)$.

In particular, if $\chi(K) \neq 0$, it follows that there exists a connected family of inscribed simplices similar to \(\mathbf x\) containing a simplex of every pose. 
Incidentally, this also extends the degree computation of \cite{CDM} to embedded spheres without the isotopy assumption (in fact, to embedded rational homology spheres, by Alexander duality \cite[Corollary~VI.8.7]{Bredon}).
\end{rem}
%

\begin{rem}[Lower-dimensional convex spheres] 
	Let \(K\) be a \(C^1\) convex body containing the origin in its interior. Combining our $K$-spherical Blaschke--Petkantschin formulas 
	with the affine Blaschke--Petkantschin formula
	\cite[Theorem~7.2.7]{SW}
	yields analogous formulas for lower-dimensional spheres.
	We focus here on Corollary \ref{cor:BP-sphere-functions}.
	If  $L \subset \R^d$ is a linear subspace, the body $K$ induces two convex bodies in $L$, the  section $K\cap L$ or the orthogonal projection $\Pi_LK$. We make one choice throughout, denote it by $K_L$ and write ${\Sigma_L}:=\partial_LK_L$ for its boundary inside $L$.
	Let $\nu_{d,m}$ be Haar probability measure on the linear Grassmannian $G(d,m)$, $2 \leq m \leq d$, and set
	\[
	b_{d,m}:=
	\frac{\omega_{d-m+1}\cdots\omega_d}{\omega_1\cdots\omega_m},
	\qquad
	\omega_k:=\sigma_{S^{k-1}}(S^{k-1}) = \frac{2\pi^{k/2}}{\Gamma(k/2)}.
	\]
	Define the weighted angular {factor}
	\[
	{\A}_{d,m}(K_L):=(m!)^{d-m+1}
	\int_{{\Sigma_L^{m+1}}}
	|\cD(\bu)|^{d-m}|{\cA_{\Sigma_L}}(\bu)|
	\,{\sigma_{\Sigma_L}^{m+1}}(\d\bu),
	\]
	where all quantities are understood intrinsically in $L$.
	For an affinely independent tuple
	$\bx=(x_0,\ldots,x_m)$, let $H_{\bx}$ be its affine hull
	and $L_{\bx}:=H_{\bx}-H_{\bx}$ the corresponding linear subspace. Put
	\[
	\cS_K^{(m)}(\bx):=
	\{(z,\rho)\in H_{\bx}\times(0,\infty): \bx \subset {\Sigma_{L_{\bx}}}(z,\rho)\}.
	\]
	Then, for every non-negative measurable function
	$f:\R^d\times(0,\infty)\to\R$,
	\begin{equation*}
		\begin{aligned}
			&\int_{(\R^d)^{m+1}}
			\sum_{(z,\rho)\in\cS_K^{(m)}(\bx)}
			f(z,\rho)\,\d\bx\\
			&\qquad =
			b_{d,m}
			\left(\int_{G(d,m)}{\A}_{d,m}(K_L)\,\nu_{d,m}(\d L)\right)
			\int_{\R^d}\int_0^\infty
			f(z,\rho)\rho^{md-1}\,\d\rho\,\d z.
		\end{aligned}
	\end{equation*}
\end{rem}

\subsection{The angular {factor}}\label{sec:angular}

In this section we restrict attention to convex $K${, write $\Sigma=\del K$}, and discuss some properties of the angular {factor} ${\A}(K)$, defined by \eqref{eq:angular-constant}. While we do not know a closed formula for ${\A}(K)$ in general, we give two useful dual representations. First, we use the normal map
\[
{n_\Sigma} : {\Sigma} \to \bS^{d-1}
\]
to transfer the integration onto the Euclidean sphere.  The measure $S_{d-1}(K,\cdot) := ({n_\Sigma})_* {\sigma_\Sigma}$ is known as the \emph{surface area measure} of $K$ (see e.g. \cite{Schneider}). Noting that, by \eqref{eq:Theta-def}, \({\theta_\Sigma}(x) = h_K({n_\Sigma}(x))\), where $h_K$ is the \emph{support function} of $K$, $h_K(y) = \sup_{x\in K} \ip{x,y}$, one easily obtains
\begin{equation}\label{eq:angular_sphere_basic}
	{\A}(K) = \int_{(\bS^{d-1})^{d+1}} \left|\det\begin{pmatrix}
		u_0 & \cdots & u_d \\ h_K(u_0) & \cdots & h_K(u_d)
	\end{pmatrix}\right| \,\prod_{i=0}^{d}S_{d-1}(K,\d u_i).
\end{equation}
 In fact, both definitions \eqref{eq:angular-constant} and  \eqref{eq:angular_sphere_basic} are well-defined, and coincide, for general convex bodies; for the former we recall that the normal ${n_\Sigma}$ exists ${\sigma_\Sigma}$-almost everywhere. Moreover, from \eqref{eq:angular_sphere_basic} it follows readily that this extension is continuous in the Hausdorff topology; indeed, under Hausdorff convergence surface area measures are weakly convergent \cite[\S~4.2]{Schneider}, and support functions converge uniformly \cite[\S~1.8]{Schneider}.

If $K$ contains the origin in its interior we additionally have the following polar representation. Let
$g_K$ be the \emph{gauge functional} of $K$, $g_K(x)=\inf\{r > 0 \,:\, x \in rK\}$. Its (a.e. defined) gradient $\nabla g_K$ maps ${\Sigma}$ to the boundary of the \emph{polar body}
\[
K^\circ = \{y \in \R^d \,:\, \ip{y,x} \leq 1 \,\,\forall x \in K\}.
\]
The measure $\d \mu_K := {\theta_\Sigma} \d {\sigma_\Sigma}$ is known as the \emph{cone measure} on ${\Sigma}$, and denoting by $\nu_K := (\nabla g_K)_* \mu_K$  the push-forward measure on $\del K^\circ$ we get (using the relation ${n_\Sigma} = {\theta_\Sigma} \nabla g_K$)
\begin{equation}\label{eq:angular_polar_basic}
	{{\A}(K)=d!\int_{(\partial K^\circ)^{d+1}}
			|\cD(\mathbf u)|\nu_K^{d+1}(\d {\mathbf u}).}
\end{equation}
%
%

 As noted in Section \ref{sec:background}, the limiting case of $\ell_p$-balls $K=\bB^d_p$, $p \to \infty$, is of relevance in applications. The aforementioned continuous extension identifies the angular {factor} in this limiting case as ${\A}(\bB_\infty^d)$, which can be evaluated explicitly.

\begin{lem}\label{lem:p-infinity}
	For fixed $d$, 
	\[
	\lim_{p\to\infty}{\A}(\bB_p^d)  = {\A}(\bB^d_\infty) = {d(d+1)! 2^{d(d+1)-1}}.
	\]
\end{lem}

Moreover, in the planar case, ${\A}(K)$ has a simple formula.

\begin{lem}\label{lem:angular-plane}
Let $K \subset \R^2$ be a convex body. Then
\(
{\A}(K) = 24 |K|^2.
\)
\end{lem}

Finally, let us note that the quotient
\begin{equation*}
	R(K):=\frac{{\A}(K)}{|K|^d}
\end{equation*}
is an \emph{affine invariant} of $K$. Indeed, for \(A\in GL(d)\) and \(b\in\mathbb R^d\), applying the change of variables
\[
\mathbf x\mapsto A\mathbf x,\qquad
(z,\rho)\mapsto(Az-\rho b,\rho)
\]
in Corollary~\ref{cor:BP-sphere-functions}. gives \({\A}(AK+b)=|\det A|^d {\A}(K)\), which extends by Hausdorff continuity to all convex bodies. The polar representation \eqref{eq:angular_polar_basic} realizes $R(\cdot)$ as a `Sylvester-type' random-simplex volume functional, corresponding to the probability measure $\nu_K/(d|K|)$ on $\del K^\circ$. Extremal problems for such functionals are classical in convex geometry, see e.g. \cite{BauerSchneider1995}. By Lemma \ref{lem:angular-plane}, the planar problem here is trivial, as $R(K)\equiv 24$. In higher dimensions, numerical simulations suggest ellipsoids as candidate minimizers, but we have not been able to determine the extremizers.


\subsection{Poisson--Delaunay simplices in Minkowski norms}\label{sec:Delaunay}

In this section, $K\subset\R^d$ is a $C^1$, centrally symmetric strictly convex body. In other words, it is the unit ball of a  symmetric \emph{Minkowski norm} $g_K$ on $\R^d$, and ${\Sigma=\del K}$ is its unit sphere. 
Let $\eta$ be a stationary Poisson process on $\R^d$ of intensity
$\gamma>0$ (with respect to a fixed Lebesgue measure), see \cite{SW} for preliminaries on Poisson processes.
A \emph{Delaunay simplex} is a full-dimensional simplex with
vertices in $\eta$ admitting an \emph{empty} $K$-circumball, i.e. one
whose interior contains no points of $\eta$.

In the Euclidean case, these simplices almost surely tessellate
$\R^d$, forming the Poisson--Delaunay tessellation; see \cite{Moller1994, SW}
for background. This remains true for general planar Minkowski norms
(see \cite{CanasGortler}), but can fail in higher
dimensions \cite{SchaudtDrysdale1992}.
In the general setting, since a simplex may have several empty circumballs, we consider
the collection $Y$ of all pairs $(S,z)$, where $S$ is a Delaunay
simplex and $z$ is the center of one of its empty circumballs.

The \emph{typical} Poisson--Delaunay simplex is, intuitively speaking, defined by choosing uniformly at random one among all Poisson--Delaunay pairs $(S,z) \in Y$ in a given realisation with circumcenter inside some large window, and then centering $S$ around $z$. 
More generally, we define the \emph{typical $m$-filled simplex} for integer $m \geq 0$. Call a full-dimensional
simplex with vertices in $\eta$ \emph{$m$-filled} if it admits
a $K$-circumball whose interior contains exactly $m$ points
of $\eta$.
Let $Y_m$ be the collection of all pairs $(S,z)$, where $S$
is such a simplex and $z$ is the center of such a circumball (in particular, $Y_0=Y$).
We denote by $\simp_{K,0}$ the space of full-dimensional simplices
having the origin as a $K$-circumcenter, equipped with the
Hausdorff Borel sigma algebra.
The {typical $m$-filled simplex}
$Z_{K,m}$ is a random element of $\simp_{K,0}$ with distribution
\[
\Q_m(\cdot)
=
\frac{\E\big[\#\{(S,z)\in Y_m:z\in W,\ S-z\in\cdot\}\big]}
{\E\big[\#\{(S,z)\in Y_m:z\in W\}\big]},
\]
where $W\subset\R^d$ is measurable with
$0<|W|<\infty$ (this quotient is independent of $W$ by stationarity,
as is also apparent from Theorem \ref{thm:typical-simplex}). The typical Poisson--Delaunay simplex is the special case $Z_K :=Z_{K,0}$.


\begin{rem}\label{rem:PD-mark-distribution}
	In the Euclidean case, the law of the typical Poisson--Delaunay simplex can be defined as
	the \emph{mark distribution} of the process of circumcenters, each marked
	by its centered simplex	(see \cite[\S~4.2 and \S~10.4]{SW}).
	Similarly, $\Q_m$ is the {mark distribution} of the stationary
	marked point process
	\(
	\sum_{(S,z)\in Y_m}\delta_{(z,S-z)}
	\)
	on $\R^d\times\simp_{K,0}$. That is, this process has intensity measure $\lambda_{K,m}\,{\rm Leb}_d\otimes\Q_m$, where the \emph{intensity} $\lambda_{K,m}\in(0,\infty)$ is the mean number of points per unit volume (see \cite[Theorem~3.5.1]{SW}).
\end{rem}

Our next result determines the law of $Z_{K,m}$ (in particular, of the typical Poisson--Delaunay simplex).
We write $[x_1,\ldots,x_k]$ for the convex hull of $x_1,\ldots,x_k$ and $\eqd$ for equality in distribution.

\begin{thm}\label{thm:typical-simplex}
	Fix an integer $m \geq 0$, and let $Z_{K,m}$ be the typical
	$m$-filled simplex associated with a Poisson process of
	intensity $\gamma$ on the normed space $(\R^d,g_K)$.
	Then
	\[
	Z_{K,m}\eqd[R_mU_0,\ldots,R_mU_d],
	\]
	where $R_m>0$ and $\bU=(U_0,\ldots,U_d)\in {\Sigma^{d+1}}$
	satisfy:
	\begin{enumerate}[(i)]
		\item $R_m$ is independent of $\bU$;
		\item $R_m$ has a generalized Gamma distribution: $\gamma|K|R_m^d\sim\Gamma(d+m,1)$;
		\item $\bU$ has joint density
		\[
		\bu\mapsto \frac{d!}{{\A}(K)}|{\cA_\Sigma}(\bu)|
		\]
		with respect to the product surface measure ${\sigma_\Sigma^{d+1}}$.
		\end{enumerate}
		Moreover, the intensity of the marked process in
		Remark~\ref{rem:PD-mark-distribution} is
		\begin{equation}\label{eq:PD-intensity}
			\lambda_{K,m}
			= \binom{d+m-1}{m}\frac{\gamma}{d^2(d+1)}\,{\A(K)\over |K|^d}.
		\end{equation}
\end{thm}

\begin{rem}
	Condition (ii) above says, in other words, that the volume of the distinguished $K$-circumball of the typical $m$-filled simplex has a Gamma distribution with shape \(d+m\) and rate \(\gamma\) (in particular, this distribution is independent of $K$). 
\end{rem}

\begin{rem}
The Euclidean case of Theorem \ref{thm:typical-simplex} follows from Miles~\cite[Theorem~2 and Eq.~(76)]{Miles1970Synopsis} (see also Cowan~\cite{Cowan2006} for a more general version of Miles' complementary theorem).
\end{rem}

The probabilistic representation from Theorem \ref{thm:typical-simplex} is particularly useful for homogeneous functionals: Suppose that $F :\simp_{K,0} \to\R$ is measurable and $k$-homogeneous, i.e. $F(tS)=t^k F(S)$, with $k \in \R$. It follows easily from Theorem  \ref{thm:typical-simplex} that  for 
$k>-d(d+m)$, we have
\begin{equation}\label{eq:typical-simplex-homogeneous-exp}
	\E F(Z_{K,m})
	= \frac{d!}{{\A}(K)(\gamma|K|)^{k/ d}}
	\frac{\Gamma(d+m+{k\over d})}{\Gamma(d+m)}
	\int_{{\Sigma^{d+1}}}
	F([\bu])\,|{\cA_\Sigma}(\bu)|\,{\sigma_\Sigma^{d+1}}(\d\bu).
\end{equation}
(The equality holds in the extended sense, whenever either side is defined.) As a sample application, we consider the proportion of \emph{acute} Poisson--Delaunay triangles in the plane. Miles proved that in the Euclidean case this proportion is ${1\over 2}$ \cite{Miles1970}. In the Minkowski case acute angles are not intrinsically defined, and a triangle is called (norm) acute \cite{AlonsoMartiniSpirova2012} if it contains its (unique) circumcenter in its interior; this definition agrees with the usual one in the Euclidean case. Thus Miles' result generalizes as follows.

\begin{prop}\label{prop:acute-PD-trinalge}
Let $Z_K$ be the typical Poisson--Delaunay triangle in the Minkowski plane $(\R^2,g_K)$. Then
\[
\P(0 \in Z_K) = {1\over 2}.
\] 
\end{prop}
In the Euclidean case, the Poisson--Delaunay simplices tessellate
$\R^d$, so almost every point is covered by exactly one empty
simplex. Edelsbrunner, Garber and Saghafian~\cite[Theorem~2.2]{EdelsbrunnerGarberSaghafian2025}
generalized this covering property to $m$-filled simplices
(which they call \emph{$m$-hefty}). Applied to the Poisson process,
their deterministic theorem gives, almost surely,
\begin{equation}\label{eq:EGS}
	\sum_{(S,z)\in Y_m}\id\{y\in S\} =\binom{d+m}{d} \quad\,\text{for almost every }y\in\R^d.
\end{equation}
For general Minkowski norms in dimensions $d\geq3$, this identity
can fail already for $m=0$, as noted above. Our next result shows
that a signed version persists in expectation. For an $m$-filled pair $(S,z)\in Y_m$ with simplex vertices
$\bx$ and radius $\rho := g_K(x_0-z)$ set
\[
\varepsilon(S,z):={\varepsilon_\Sigma}\left({\bx-z\over\rho}\right).
\]
This sign is independent of the ordering of the vertices
by symmetry of ${\varepsilon_\Sigma}$.
For integer $m \geq 0$, define the signed covering multiplicity by
\[
H_m(y):=\sum_{(S,z)\in Y_m}
\varepsilon(S,z)\id\{y\in S\}.
\]
\begin{prop}\label{prop:signed-cover}
	For every integer $m \geq 0$ and each fixed $y\in\R^d$,
	\[
	\E H_m(y)=\binom{d+m}{d}.
	\]
\end{prop}

\begin{rem}
In the plane all signs are positive by Lemma~\ref{lem:planar_sisgns}, so Proposition~\ref{prop:signed-cover} gives the unsigned identity \eqref{eq:EGS} in expectation.
\end{rem}


%

\subsection{Containment of random circumballs}\label{sec:containment}


In this section we apply our Blaschke--Petkantschin formula to the following question of geometric probability. Let $K,L\subset\R^d$ be convex bodies with $\Sigma=\del K$ of class $C^1$. Sample independent uniform points $X_0,\ldots,X_d$ in $L$, and denote the expected number
of their $K$-circumspheres contained in $L$ by
\[N(L, K) = \E \left[\# \{(z,\rho) \in {\cS_\Sigma}(X_0, \ldots, X_d) \,:\, {\Sigma}(z,\rho) \subset L\}\right].
\]

In the Euclidean case, or when $d=2$, the $K$-circumsphere is
almost surely unique, so $N(L,K)$ reduces to the probability $p(L,K)$
that it is contained in $L$.
For the Euclidean unit ball $K=B$ (in all dimensions), Affentranger~\cite{Affentranger1990} proved the sharp inequality $p(L,B)\leq p(B,B)$, with equality precisely for balls, and evaluated $p(B,B)$ explicitly. Bauer and Schneider~\cite{BauerSchneider1995} extended the sharp inequality to general planar $K$, but left $p(K,K)$ unevaluated. They further suggested looking for its extremizers.

Our next result extends their inequality to arbitrary Minkowski norms:

\begin{thm}\label{thm:containment} In the setting above,
	\begin{equation*}
		N(L,K)  \leq  N(K,K) = {1 \over d^2 \binom{d+d^2}{d}} \cdot {{\A}(K) \over |K|^d} ,
	\end{equation*}
	with equality if and only if $L$ is homothetic to $K$. Here ${\A}(\cdot)$ is the angular {factor} \eqref{eq:angular-constant}.
\end{thm}

Our theorem allows us to make Bauer and Schneider's sharp
inequality explicit: by Lemma \ref{lem:angular-plane},
$p(L,K)\leq 2/5$ in the plane, with equality precisely for $L$ homothetic to $K$.
We can also answer their extremal question, albeit in a somewhat disappointing manner: $p(K,K)=2/5$ for every planar $C^1$ convex $K$.
In higher dimensions, the analogous question of extremizing
$N(K,K)$ is equivalent to extremizing $R(K)$, as discussed
in Section \ref{sec:angular}.

\subsection{Mass partitions by bounding hypersurfaces}\label{sec:mass-partitions}
We next consider a variant of the classical \emph{ham-sandwich problem}: given $d+1$ measures on $\R^d$, can a single set of prescribed shape
capture a specified fraction of each measure? We recall a few results
relevant to ours, see \cite{RoldanPensadoSoberon2022} for a broader survey of mass partitions.

The generalized ham-sandwich theorem of Stone and Tukey~\cite{StoneTukey1942} implies, in particular, that any \(d+1\) finite absolutely continuous measures on \(\mathbb R^d\) can be simultaneously bisected by a Euclidean sphere or a hyperplane. This was generalized by Schnider and Soberón~\cite[Theorem~2.1]{SchniderSoberon2025}, who proved that the same holds with the Euclidean sphere replaced by any fixed smooth star-shaped hypersurface. A different generalization was obtained by Bárány, Hubard and Jerónimo~\cite[Theorem~1]{BaranyHubardJeronimo2008}: They proved that, for \(d+1\) \emph{well-separated} convex bodies, arbitrary prescribed volume fractions can be cut off by a unique \emph{transversal} Euclidean sphere (see definitions below).

Our result combines these two directions. We establish the existence of a transversal homothet of a fixed smooth bounding hypersurface \({\Sigma}=\partial K\) with \(\chi(K)\neq 0\), cutting off arbitrary prescribed fractions of \(d+1\) measures under suitable assumptions.



Following \cite{BaranyHubardJeronimo2008}, we call {a} \({\Sigma}\)-homothet transversal (to the family \(A_0,\ldots,A_d\)) if it meets every \(A_i\), and say that the subsets $A_0, \ldots, A_d \subset \R^{d}$ are well-separated if $\cD$ has constant (non-zero) sign on $A_0 \times \cdots \times A_d$. After relabelling, we may and do assume that this sign is positive.

\begin{thm}\label{thm:cookie-cutters}
	Let ${\Sigma}=\del K$ be a smooth bounding hypersurface with $\chi(K)\neq 0$. Let $\mu_0, \ldots, \mu_d$ be probability measures on $\R^d$ with compact and well-separated supports $A_i := \supp \mu_i$. Assume that each $\mu_i$ assigns zero measure to all ${\Sigma}$-homothets.	Then for every $a \in [0,1]^{d+1}$ there exists {a} ${\Sigma}$-homothet ${\Sigma}(z,\rho)$ transversal to the $A_i$ such that
	\[
	\mu_i(z+\rho K)=a_i \quad  \text{for all}\quad  0\leq i\leq d.
	\]
\end{thm}

%
%

As noted in \cite{BaranyHubardJeronimo2008}, prescribing fractions
$a_i\in\{0,1\}$ leads to the \emph{common supporting hypersurface}
problem: A bounding hypersurface ${\Sigma}=\del K$ meeting a compact
set $A$ is called a \emph{near support} of $A$ if
$A\cap\Int K=\emptyset$, and a \emph{far support} if $A\subseteq K$.
For Euclidean spheres, Kramer and N\'emeth
\cite{KramerNemeth1973,KramerNemeth1974} proved existence of common
supports of any prescribed type for well-separated compact sets,
with uniqueness under additional assumptions.
For convex sets in the plane, Klee, Lewis and von Hohenbalken
\cite{KleeLewisVonHohenbalken1997} extended this result to smooth
convex spheres, with uniqueness under strict convexity.
The following corollary answers their existence question
in dimensions $d\geq 3$.

\begin{cor}\label{cor:supporting-hypersurface}
	Let ${\Sigma}=\del K$ be a smooth bounding hypersurface with
	$\chi(K)\neq 0$, and let $A_0,\ldots,A_d$ be non-empty well-separated
	compact sets in $\R^d$. For every partition
	$N\sqcup F=\{0,\ldots,d\}$, there exists {a} ${\Sigma}$-homothet
	providing near support for $A_i$, $i\in N$, and far support
	for $A_i$, $i\in F$.
\end{cor}

Indeed, if each $A_i$ is the closure of its interior, Corollary \ref{cor:supporting-hypersurface} follows immediately by applying Theorem \ref{thm:cookie-cutters} to the normalized volume measures on the $A_i$ with $a_i=1$ for $i\in F$ and $a_i=0$ for $i\in N$. The general case follows by applying this to (still well-separated) closed $\eps$-neighbourhoods of the $A_i$ and letting $\eps\to 0$ (extracting a convergent sub-sequence as in the proof Theorem \ref{thm:cookie-cutters}).

\section{Proofs of Blaschke--Petkantschin formulas}\label{sec:proof-BP}
In this section we prove our two main Blaschke--Petkantschin (henceforth abbreviated BP) formulas. We begin with some general notation. Recall the definition the BP map
\begin{equation}\label{eq:BP-map}
	{\BP_\Sigma}: {\cM_\Sigma} \to (\R^d)^{d+1}, \quad (\rho,z,\bu) \mapsto (z+\rho \bu),
\end{equation}
defined on the space of marked ${\Sigma}$-homothets,
\[
{\cM_\Sigma} :=  (0,\infty) \times \R^d \times{\Sigma^{d+1}},
\]
where $(\rho,z,\bu)$ represents the homothet ${\Sigma}(z,\rho)$
with marked points $z+\rho \bu$.
We equip ${\cM_\Sigma}$ with the product Riemannian metric,
using the Euclidean metrics on $\R^d$ and $(0,\infty)$
and the induced metric on ${\Sigma}\subset\R^d$.
The resulting Riemannian volume measure is
\begin{equation}\label{eq:dV-S_K}
	\d V_{{\cM_\Sigma}}(\rho,z,\bu)
	= \d\rho\,\d z\,{\sigma_\Sigma^{d+1}}(\d\bu).
\end{equation}

We use the standard orientations on $\R^d$ and $(0,\infty)$. We orient $\Sigma^{d+1}$ using its natural \emph{product co-orientation}: For $\bu \in \Sigma^{d+1}$ let \(N_i=(0,\ldots,n_\Sigma(u_i), \ldots,0)\) be the outward unit normal to the \(i\)-th factor of \(\Sigma^{d+1}\) in \((\mathbb R^d)^{d+1}\). An ordered basis $\cB$ of $T_{\bu}\Sigma^{d+1}$ is declared positive precisely when $N_0, \ldots, N_d ,\cB$ is positively oriented in $(\R^d)^{d+1}$. We orient ${\cM_\Sigma}$ by the product convention: a positive tangent basis is obtained by concatenating positive bases of its factors in the order $\rho,z,\bu$.
%

\subsection{The unoriented BP formula}\label{subsec:BP-unsigned}

Here we prove Theorem \ref{thm:BP_general}. The theorem is an application of the area formula, in the following form (\cite{Federer1969}, see also \cite[Theorem~3.9]{EvansGariepy2015} or \cite[Corollary~13.4.6]{BZ}): Suppose $X \xrightarrow[]{\Phi} Y$ is a $C^1$ map between Riemannian manifolds of equal dimensions. Then for every non-negative measurable function $g : X \to [0,\infty)$ one has 
\begin{equation}\label{eq:area}
	\int_Y \sum_{x \in \Phi^{-1}(y)} g(x) \, \d V_Y(y) = \int_X g(x) |J_\Phi(x)| \,\d V_X(x),
\end{equation}
where $\d V_X$, $\d V_Y$ denote the Riemannian volume measures on $X$ and $Y$ and $J_\Phi := \det D \Phi$ the Jacobian of $\Phi$. 
We wish to apply this formula to the BP map
\[
{\BP_\Sigma} : {\cM_\Sigma} \to (\R^d)^{d+1}.
\]
To this end we first compute its Jacobian.

\begin{lem}\label{lem:Jabobian}
The BP map ${\BP_\Sigma}$ has signed Jacobian
\[
{J_\Sigma}(\rho,z,\bu) = \det  D{\BP_\Sigma}(\rho,z,\bu)  =   d!\, \rho^{d^2-1} \, {\cA_\Sigma}(\bu). 
\]
\end{lem}

This computation is carried out below. First we use it to prove the unsigned BP formula.

\begin{proof}[Proof of Theorem~\ref{thm:BP_general}]
	We apply the area formula \eqref{eq:area} to the BP map ${\BP_\Sigma}:{\cM_\Sigma} \to (\R^d)^{d+1}$. Since every fiber ${\BP_\Sigma^{-1}}(\bx)$ is in bijection with ${\cS_\Sigma}(\bx)$ via $(\rho,z,\bu)\mapsto(z,\rho)$, with inverse $(z,\rho)\mapsto(\rho,z,(\bx-z)/\rho)$,	we get
	\begin{align*}
		\int_{{(\R^d)}^{d+1}} \sum_{(z,\rho)\in {\cS_\Sigma}(\bx)} f\left(\rho,z, {\bx-z \over \rho}\right) \,\d\bx  
		&= \int_{{\cM_\Sigma}} f(\rho,z,\bu) |{J_\Sigma}|(\rho,z,\bu) \,\d V_{{\cM_\Sigma}}.
	\end{align*}
	Now combining Lemma \ref{lem:Jabobian} with \eqref{eq:dV-S_K} gives 
	\begin{align*}
		|{J_\Sigma}|(\rho,z,\bu) \,\d V_{{\cM_\Sigma}} &=  
		d!\,\rho^{d^2-1}\, |{\cA_\Sigma}(\bu)| \,{\sigma_\Sigma^{d+1}}(\d\bu) \,\d\rho\,\d z,
	\end{align*}
	completing the proof.
\end{proof}

It remains therefore to compute the Jacobian of ${\BP_\Sigma}$.
			
\begin{proof}[Proof of Lemma \ref{lem:Jabobian}]
Differentiation of \eqref{eq:BP-map} gives
\begin{equation}\label{eq:DT-Sigma-explicit}
	D_{(\rho,z,\bu)} \BP_\Sigma[\dot\rho,\dot z,\dot\bu]
	=\dot\rho\bu+\dot z+\rho\dot\bu.
\end{equation}
Identifying $T_\bu\Sigma^{d+1}$ naturally with a subspace of both the source and target tangent spaces, we see from \eqref{eq:DT-Sigma-explicit} that $D\BP_\Sigma$ preserves this subspace and acts on it as multiplication by $\rho$. 
Its orthogonal complement in the target has orthonormal basis $N_0,\ldots,N_d$, with respect to which the orthogonal projection of \eqref{eq:DT-Sigma-explicit} onto this complement is given by
\[
(\dot\rho,\dot z)\mapsto \big(\ip{\bu,N_i}\dot\rho+\ip{\dot z,n_\Sigma(u_i)}\big)_{i=0}^d=
\big(\theta_\Sigma(u_i)\dot\rho+\ip{\dot z,n_\Sigma(u_i)}\big)_{i=0}^d.
\]
Choose now positive orthonormal tangent bases: Fix a positive orthonormal basis $\cB$ of $T_\bu\Sigma^{d+1}$. For $\cM_\Sigma$, take the standard bases of the two Euclidean factors, followed by $\cB$. For $(\R^d)^{d+1}$, take the basis $(N_0,\ldots,N_d,\cB)$. 
In these bases, $D\BP_\Sigma$ is represented by
\[
\begin{pNiceArray}{c|c}
	A & 0 \\
	\hline
	* & \rho\id_{d^2-1}
\end{pNiceArray},
\qquad\text{where}\qquad
A=\begin{pmatrix}
	\theta_\Sigma(u_0) & n_\Sigma(u_0)^T\\
	\vdots & \vdots\\
	\theta_\Sigma(u_d) & n_\Sigma(u_d)^T
\end{pmatrix}.
\]
Computing the block determinant and comparing with
\eqref{eq:A_K} yields
\[
J_\Sigma(\rho,z,\bu)=\rho^{d^2-1}\det A
=d!\rho^{d^2-1}\cA_\Sigma(\bu). \qedhere
\]
\end{proof}

\subsection{Preliminaries about mapping degrees}\label{sec:degree}
We recall the definition and basic properties of the mapping degree, following  \cite[Ch.~III]{OutereloRuiz2009}, including the extension to $C^1$ regularity in \cite[\S~III.4]{OutereloRuiz2009}.

Let $M \xrightarrow{\Phi} N$ be a proper $C^1$ map between two oriented manifolds without boundary, with $\dim M = \dim N$ and $N$ connected. Here, proper means that preimages
of compact sets are compact. A value $y\in N$ is regular if the differential $D_x\Phi$ is invertible for every $x\in\Phi^{-1}(y)$. By Sard's theorem \cite[Theorem~3.1.3]{Hirsch1976}, almost every $y\in N$ is regular. The \emph{mapping degree} of $\Phi$ is the integer 
\begin{equation*}
	\deg \Phi = \sum_{x \in \Phi^{-1}(y)} \sign \det D_x\Phi,
\end{equation*}
where $y$ is any regular value. This sum is finite (due to properness) and independent of the regular value $y$ \cite[Definition~III.1.4]{OutereloRuiz2009}.

The degree is invariant under proper homotopies \cite[Proposition III.1.9]{OutereloRuiz2009}. It is multiplicative under composition: if $M \xrightarrow{\Phi} N \xrightarrow{\Psi} P$ are maps as above, $\deg(\Psi \circ \Phi) = \deg(\Psi) \deg (\Phi)$ \cite[Proposition III.1.7]{OutereloRuiz2009}. Additionally, if $W$ is a compact oriented $C^1$ manifold of dimension $n \geq 2$ with boundary, $\Phi:W\to\R^n$ is $C^1$ and $y\notin \Phi(\del W)$ is a regular value of $\Phi$, then \cite[Proposition~IV.4.5]{OutereloRuiz2009}
\begin{equation}\label{eq:deg-winding}
	\sum_{x\in \Phi^{-1}(y)} \sign\det D_x\Phi
	= \deg\left(\left.\frac{\Phi-y}{|\Phi-y|}
	\right|_{\del W}\right).
\end{equation}

Suppose now additionally that $M$ and $N$ are Riemannian
manifolds, and denote by $J_\Phi$ the (signed) Jacobian of $\Phi$.
For every measurable $g:N \to \R$ the integral degree formula gives
\begin{equation}\label{eq:deg_integral}
	\int_M(g\circ\Phi)\,J_\Phi\,\d V_M
	=\deg\Phi\int_N g\,\d V_N,
\end{equation}
whenever both integrands are integrable. Here we use an integrable extension of \cite[Corollary~III.2.4]{OutereloRuiz2009}. This
follows by standard approximation. 

 Finally, we quote Hopf's theorem expressing the Euler characteristic as the degree of the Gauss map: if $K \subset \R^d$ is a compact $d$-dimensional $C^1$ submanifold with boundary $\Sigma$, then
\begin{equation}\label{eq:Hopf}
	\chi(K) = \deg\left(n_{\Sigma}:\Sigma \to S^{d-1}\right).
\end{equation}


\subsection{The oriented BP formula}\label{sec:oriented-BP-proof}

Denote by $\cE \subset (\R^d)^{d+1}$ the set of affinely independent tuples and decompose it into connected components:
\[
\cE=\cE^+ \sqcup \cE^-,\qquad \cE^\pm = \{\bx \in (\R^d)^{d+1} \,:\, \pm \cD(\bx) > 0 \}.
\]
Write ${\cM_\Sigma^\pm} := {\BP_\Sigma^{-1}}(\cE^\pm)$. Our goal is to apply the integral degree formula \eqref{eq:deg_integral} to the restrictions 
\begin{equation*}
{\BP_\Sigma^\pm} := {\BP_\Sigma}\big|_{{\cM_\Sigma^\pm}}: {\cM_\Sigma^{\pm}} \to \cE^\pm. 
\end{equation*} 
To this end, we compute their mapping degrees.

\begin{prop}\label{prop:proper}
The restrictions ${\BP_\Sigma^\pm}$ are proper maps with degrees given by
\[
\deg \left({\BP_\Sigma^\pm}\right) = \pm \chi(K).
\]
\end{prop}
\begin{rem}\label{rem:circumsphere_exist}
	For every regular value $\bx\in\cE^\pm$ of ${\BP_\Sigma^\pm}$, Lemma~\ref{lem:Jabobian} and \eqref{eq:eps-K} give 
	${\eps_\Sigma}(\bu)=\pm\sign{J_\Sigma}(\rho,z,\bu)$ for every $(\rho,z,\bu)\in {\BP_\Sigma^{-1}}(\bx)$. Hence, by Proposition~\ref{prop:proper}, 
	\[
		\sum_{(\rho,z,\bu)\in {\BP_\Sigma^{-1}}(\bx)}{\eps_\Sigma}(\bu) =\pm\deg({\BP_\Sigma^\pm})=\chi(K).
		\]
	In particular,  ${N_\Sigma}(\bx)\geq|\chi(K)|$ and ${N_\Sigma}(\bx)\equiv\chi(K)\pmod 2$.
	By Sard's theorem these conclusions hold for almost every tuple. 
\end{rem}

The proof of Proposition \ref{prop:proper} is given below. First, we use it to deduce Theorem \ref{thm:BP_oriented}.

\begin{proof}[Proof of Theorem \ref{thm:BP_oriented}]	
		Apply the integral degree formula \eqref{eq:deg_integral} with $g(\bx) = f(\bx)\sign \cD(\bx) $. Using Proposition \ref{prop:proper} and noting that $\sign \cD({\BP_\Sigma}(\rho,z,\bu))=\sign \cD(\bu)$ this gives
\begin{align*}
			\int_{{\cM_\Sigma^{\pm}}} (f \circ {\BP_\Sigma} )   (\sign \cD(\bu)) {J_\Sigma} \, \d V_{{\cM_\Sigma^\pm}} &= \pm  \chi(K) \int_{\cE^\pm} f(\bx)\sign\cD(\bx) \,\d \bx \\
			& =  \chi(K) \int_{\cE^\pm} f(\bx) \,\d \bx,
	\end{align*}
	since by definition $\sign \cD\equiv \pm 1$ on $\cE^\pm$.  Summing these two identities	and noting that the integrand on the left-hand side vanishes outside of ${\cM_\Sigma^+}\cup {\cM_\Sigma^-}$, we obtain
\begin{align}\label{eq:BP-oreienrted-implicit}
	\int_{{\cM_\Sigma}} (f \circ {\BP_\Sigma} )   (\sign \cD(\bu)) {J_\Sigma} \, \d V_{{\cM_\Sigma}} & =  \chi(K)\int_{(\R^d)^{d+1}} f(\bx) \,\d \bx.
\end{align}
Now Lemma \ref{lem:Jabobian}, combined with \eqref{eq:dV-S_K} and the definition of ${\varepsilon_\Sigma}$, gives
\[
\bigl(\sign\cD(\bu)\bigr) {J_\Sigma}(\rho,z,\bu)\,\d V_{{\cM_\Sigma}}
= 
d!\,\rho^{d^2-1}\,
{\varepsilon_\Sigma}(\bu)\,|{\cA_\Sigma}(\bu)|\,
{\sigma_\Sigma^{d+1}}(\d\bu)\,\d\rho\,\d z.
\]
Substituting this into \eqref{eq:BP-oreienrted-implicit} proves the theorem.
\end{proof}

We return now to the computation of the degrees.

\begin{proof}[Proof of Proposition \ref{prop:proper}]
	First we prove properness. We prove it for ${\BP_\Sigma^+}$; the negative
	case is analogous. Suppose $(\rho_n,z_n,\bu_n)\in {\cM_\Sigma^+}$ is a sequence with
	\[
	\bx_n :={\BP_\Sigma}(\rho_n,z_n,\bu_n)\longrightarrow\bx\in\cE^+.
	\]
	We must prove that $(\rho_n,z_n,\bu_n)$ possesses a convergent subsequence in ${\cM_\Sigma^+}$. Write
	\begin{align*}
		\bu_n & = (u_{n,0}, \ldots, u_{n,d}), \quad \bx_n  = (x_{n,0}, \ldots, x_{n,d}), \quad \bx  = (x_{0}, \ldots, x_{d}).
	\end{align*}
	After passing to a subsequence, we can assume
	$\bu_n\to\bu\in {\Sigma^{d+1}}$ and $\rho_n \to \rho \in [0,\infty]$.	Since $x_1\neq x_0$, the identity
	$x_{n,1}-x_{n,0}=\rho_n(u_{n,1}-u_{n,0})$ shows that $\rho=0$ is impossible.
	Let us rule out $\rho=+\infty$: If that were the case, then
	\[
	u_{n,i}-u_{n,0}
	=\frac{x_{n,i}-x_{n,0}}{\rho_n}\longrightarrow0,
	\]
	so all components of $\bu$ coincide, i.e. $\bu = (u, \ldots, u)$ with some $u\in {\Sigma}$. 
	By definition,
	\[
	\frac{u_{n,i}-u_{n,0}}{|u_{n,i}-u_{n,0}|}
	=
	\frac{x_{n,i}-x_{n,0}}{|x_{n,i}-x_{n,0}|}
	\longrightarrow
	\frac{x_i-x_0}{|x_i-x_0|}.
	\]
	Since all  the $u_{n,i} \in {\Sigma}$ and $u_{n,i}\neq u_{n,0}$ for all $i$, it follows that $x_i-x_0\in T_u{\Sigma}$ for all $1\leq i\leq d$, contradicting the affine independence of $\bx$. Consequently, \(\rho\in(0,\infty)\) and hence also \(z_n=x_{n,0}-\rho_nu_{n,0}\to z:=x_0-\rho u_0\). By continuity, the limit		
	\((\rho,z,\mathbf u)\in \cM_\Sigma^+\), proving properness.

	Next we compute the mapping degrees, following Gromov \cite[Proposition 1]{Gromov1969}. 
	Choose a global $C^1$ defining function $g:\R^d \to \R$ for $K$, i.e. 
	\[
	K = \{g \leq 0\}, \quad \Sigma = \{g = 0\}, \quad \text{and}\quad \nabla g  \neq 0 \text{ on } \Sigma,
	\]
	such that $g \equiv 1$  outside some compact set. 
	Fix a regular value $\bx \in \cE^\pm$ of $\BP_\Sigma^{\pm}$ and put $e_i=x_i-x_0$ for $0\leq i\leq d$. 
	Define the function
	\[
	G_{\bx} : (0,\infty) \times \Sigma \to \R^d, \quad (t, u_0) \mapsto (g(u_0 + te_i))_{i=1}^d.
	\]
	Here we orient  $(0,\infty) \times \Sigma$ as the boundary of $(0,\infty) \times K$. We observe that its zeroes are in bijection with $\BP_\Sigma$-preimages of $\bx$ via
	\[
	G_\bx^{-1}(0)\longrightarrow \BP_\Sigma^{-1}(\bx),
	\qquad
	(t,u_0)\longmapsto
	\left(t^{-1},x_0-t^{-1}u_0,
	(u_0+te_i)_{i=0}^d\right)
	\]
	We claim that \(0\) is a regular value of \(G_{\mathbf x}\) and that corresponding local signs agree. In particular,
	\begin{equation}\label{eq:deg-BP-Gx}
		\deg \BP_\Sigma^\pm = \sum_{(t,u_0)\in G_{\mathbf x}^{-1}(0)} \sign\det DG_{\mathbf x}(t,u_0).
	\end{equation}
	To this end extend $G_\bx$ as follows: 
	\[
	\widehat{G}_{\bx} : (0,\infty) \times \R^d \to \R^{d+1}, \quad (t, u_0) \mapsto (g(u_0 + te_i))_{i=0}^d.
	\]
	Let $(t,u_0)$ be a zero of $G_\bx$. 
	Since the restriction of \(\widehat{G}_{\mathbf x}\) to \((0,\infty)\times\Sigma\) is \((0,G_{\mathbf x})\), and the derivative of its first component in the outward normal direction \(n_\Sigma(u_0)\) is positive, our orientation convention gives
	\[
	\det D\widehat{G}_{\mathbf x}(t,u_0)
	=|\nabla g(u_0)|\det DG_{\mathbf x}(t,u_0).
	\]
	On the other hand, denoting $u_i = u_0 + t e_i$ and noting that $n_i := n_\Sigma(u_i) = {\nabla g(u_i) \over |\nabla g(u_i)|}$, we get
	\begin{align*}
		\det D\widehat{G}_{\bx} (t,u_0) = \prod_{i=0}^d |\nabla g(u_i)| \det 
		\begin{pmatrix}  \ip{e_0, n_0} & n_0^T \\ \vdots & \vdots \\ \ip{e_d, n_d} & n_d^T	\end{pmatrix} .
	\end{align*}
	Multiplying the first column by $t$ and adding to it the last columns multiplied by $u_0$ gives the entries
	\[
	t\ip{e_i, n_i}+\ip{u_0, n_i} = \ip{u_i,n_i} = \theta_\Sigma(u_i).
	\]
	Comparing with \eqref{eq:A_K} we see that the sign of $\det D\widehat{G}_{\bx}(t,u_0)$ agrees with that of $\cA_\Sigma(\bu)$, hence in view of Lemma \ref{lem:Jabobian}, also with that of $\sign \det D\BP_\Sigma$. This implies regularity of $0$ and \eqref{eq:deg-BP-Gx}.

	It remains to compute the sum in \eqref{eq:deg-BP-Gx}. By properness of $\BP_\Sigma^\pm$ all the preimages lie in some bounded cylinder $(a,b) \times \Sigma$. 
	Applying $ \eqref{eq:deg-winding}$ with $W = [a,b] \times \Sigma$ and using \eqref{eq:deg-BP-Gx}, 
	we see that (in view of our orientation choice) $\deg \BP_\Sigma^\pm = \deg N_a- \deg N_b$, where 
	\[
	N_t:  \Sigma \to S^{d-1}, \quad u_0 \mapsto {G_\bx(t,u_0) \over |G_\bx(t,u_0)|}.
	\]
	In view of our construction of $g$, for large enough $b$, $G_\bx(b,u_0) \equiv (1,\ldots, 1)$, hence $\deg N_b = 0$. On the other hand, since $g \in C^1$ we have, denoting $E=(e_1,\ldots,e_d)^T\in GL(d)$, 
	\[
	t^{-1}G_\bx(t,u_0) \xrightarrow[t \to 0]{} E \cdot\nabla g(u_0) = |\nabla g(u_0)| E  \cdot n_\Sigma(u_0) \quad \text{(uniformly in $u_0$)}.
	\]
	In particular, for sufficiently small $a>0$, normalized map $N_a$ is homotopic to the map
	\[
	\Sigma \to S^{d-1}, \quad u_0 \mapsto {E \cdot n_\Sigma(u_0) \over |E \cdot  n_\Sigma(u_0)|}.
	\]
	This map is the composition of the Gauss map $n_\Sigma$ with the map $S^{d-1} \to S^{d-1}$, $v \mapsto {E \cdot v \over |E \cdot  v|}$. By \eqref{eq:deg-winding} and $\bx\in\cE^\pm$ the latter has degree $\sign \det E = \pm 1$. Multiplicativity of the degree and Hopf's theorem \ref{eq:Hopf} imply
	\[
	\deg \BP_\Sigma^\pm=\deg N_a= \pm \deg n_\Sigma= \pm \chi(K).
	\]
	This completes the proof.
\end{proof}

Finally, let us prove non-negativity of $\eps_\Sigma$ in the planar convex case.
\begin{proof}[Proof of Lemma \ref{lem:planar_sisgns}]
	Using the Definition \eqref{eq:Delta_d}, \eqref{eq:A_K} of $\cD$ and ${\cA_\Sigma}$, and multiplying the bottom two rows of the latter matrix by $(-1)$, we get
	\begin{align*}
		4\cD(\bu) {\cA_\Sigma}(\bu) = \det \left[
		\begin{pmatrix} 1 & u_0^T \\ 1 & u_1^T \\ 1 & u_2^T \end{pmatrix}
		\begin{pmatrix} {\theta_\Sigma}(u_0) & {\theta_\Sigma}(u_1) & {\theta_\Sigma}(u_2)  \\ -{n_\Sigma}(u_0) & -{n_\Sigma}(u_1) & -{n_\Sigma}(u_2)\end{pmatrix}  \right] =: \det(p_{ij}),
	\end{align*}
	where, by \eqref{eq:Theta-def}, $p_{i,j}= \ip{u_j-u_i,{n_\Sigma}(u_j)}$. In particular, $p_{ii}=0$ and $p_{ij}\geq 0$ by convexity. It follows easily that $\det (p_{ij}) \geq 0$, implying the first assertion. Moreover, if $K$ is strictly convex and the $u_i$ are distinct, we get $p_{ij}>0$ for all $i \neq j$, which implies the second.
\end{proof}

\section{Proofs for the angular {factor} and applications}\label{sec:proof-rest}

In this section we prove all other results from Section \ref{sec:intro} regarding the angular {factor}, Poisson--Delaunay simplices,  containment probabilities and mass partitions.

\subsection{The angular {factor}}\label{subsec:angular-proofs}

We start with the computation of the angular {factor} for the $\ell_\infty$ unit ball. 

\begin{proof}[Proof of Lemma \ref{lem:p-infinity}]
	By Hausdorff continuity (see Section \ref{sec:angular}), ${\A}(\bB_p^d) \xrightarrow[]{}{\A}(\bB_\infty^d)$ as $p\to\infty$. 
We compute the latter using the spherical representation \eqref{eq:angular_sphere_basic}. Each facet of $\bB_\infty^d$
has area $2^{d-1}$ and is mapped by the Gauss map to its outer unit normal in $ \cV:=\{\pm e_i:1\leq i\leq d\}$. Hence, denoting $\Sigma=\del\bB_\infty^d$,
\[
S_{d-1}(\bB_\infty^d,\cdot) = ({n_\Sigma})_*{\sigma_\Sigma} =2^{d-1}\sum_{v\in\cV}\delta_v.
\]
Since $h_{\bB_\infty^d}(v)=1$ for every $v\in\cV$, comparing \eqref{eq:A_K} and \eqref{eq:Delta_d} and using \eqref{eq:angular_sphere_basic} gives
\begin{equation}\label{eq:C-l-inf-sum}
	{\A}(\bB_\infty^d)
	=d!\,2^{(d-1)(d+1)}
	\sum_{\bv\in\cV^{d+1}}|\cD(\bv)|.
\end{equation}
	A tuple in $\cV^{d+1}$ spans a non-degenerate simplex precisely
	when it consists of one antipodal pair and one vertex on each
	remaining coordinate axis. There are
	$d\,2^{d-1}(d+1)!$ such ordered tuples, each spanning a simplex
	of volume $2/d!$. Hence \eqref{eq:C-l-inf-sum} gives 
	\begin{align*}
		{\A}(\bB_\infty^d)&
		=d!\,2^{(d-1)(d+1)}
		\cdot d\,2^{d-1}(d+1)!\cdot\frac{2}{d!}\\
		&=d(d+1)!\,2^{d(d+1)-1}.
		\qedhere
	\end{align*}
\end{proof}

Next we compute the angular {factor} for planar bodies.

\begin{proof}[Proof of Lemma \ref{lem:angular-plane}]
	By Hausdorff continuity we may assume  that $K$ is smooth and strictly convex. Lemma \ref{lem:planar_sisgns} then implies that ${\cA_\Sigma}(\bu) > 0$ holds precisely for counterclockwise cyclically ordered triples. Denoting by $\cC_3 \subset {\Sigma^3}$ the set of such triples, symmetry gives
	\[
	{\A}(K)=2\int_{{\Sigma^3}}|{\cA_\Sigma}(\bu)|\,{\sigma_\Sigma^3}(\d\bu)
	=4\int_{\cC_3}{\cA_\Sigma}(\bu)\,{\sigma_\Sigma^3}(\d\bu).
	\]
	Choose a counterclockwise, $L$-periodic arclength
	parametrization $\gamma: \R\to {\Sigma}$ and set
	\[
	v(t)=\gamma'(t),\quad n(t)={n_\Sigma}(\gamma(t)), \quad \theta(t)={\theta_\Sigma}(\gamma(t))=\ip{n(t),\gamma(t)}.
	\]
	Additionally, the parametrization identifies $\cC_3$ as
	\[
	\cC_3 = \left\{ \big(\gamma(s),\gamma(t),\gamma(r)\big)\,:\,  0\leq s<t<r<s+L< 2L \right\}.
	\]
	Using the definition \eqref{eq:A_K} of ${\cA_\Sigma}$
	\begin{align*}
		{\A}(K)&=2\int_0^L\int_s^{s+L}\int_t^{s+L}
		\det\begin{pmatrix} n(s)&n(t)&n(r)\\ \theta(s)&\theta(t)&\theta(r)\end{pmatrix}
		\,\d r\,\d t\,\d s.
	\end{align*}	
	Expand the determinant along the bottom row; the resulting three terms have equal integrals by cyclic relabeling of the points. Hence
	\[
	{\A}(K)=6\int_0^L\theta(s)
	\left[\int_s^{s+L}\int_t^{s+L}
	\det(n(t),n(r))\,\d r\,\d t\right]\d s.
	\]
Using $v=Jn$, where $J$ is the positive quarter-turn in the plane, and periodicity (in particular $\int_0^L n(t)\,\d t=-J\int_0^L v(t)\,\d t=0$), the inner integral is
	\begin{align*}
		-\int_s^{s+L}\int_t^{s+L}
		\ip{n(t),v(r)}\,\d r\,\d t &= \int_s^{s+L}\ip{n(t),\gamma(t)-\gamma(s)} \,\d t = \int_0^L \theta(t)\,\d t.
	\end{align*}
	Finally, by Green's formula $\int_0^L\theta(s)\,\d s=2|K|$, and we conclude that
	\[{\A}(K)= 6\left( \int_0^L \theta(s)\,\d s\right)^2=24|K|^2. \qedhere \]

\end{proof}

\subsection{Typical Poisson--Delaunay simplices}\label{subsec:Delaunay-proofs}

		\begin{proof}[Proof of Theorem~\ref{thm:typical-simplex}]
			 Put $p_m(t)={e^{-t}t^m / m!}$. Identifying an $m$-filled simplex $S$ with its vertices $\bx\in\eta_{\neq}^{d+1}$ (where the subscript denotes pairwise distinct tuples), the multivariate Mecke formula \cite[Corollary~3.2.3]{SW} and Poisson counting probability give,
			for $F:\R^d\times\simp_{K,0}\to [0,\infty)$, 
			\begin{align*}
				\E\sum_{(S,z)\in Y_m}F(z,S-z)
				&=\frac{1}{(d+1)!} 	\E\sum_{\bx\in\eta_{\neq}^{d+1}}\sum_{(z,\rho)\in{\cS_\Sigma}(\bx)} \id\{\eta({\rm Int}(\rho K+z))=m\} 	F(z,[\bx]-z) \\
			&=\frac{\gamma^{d+1}}{(d+1)!}
			\int_{(\R^d)^{d+1}}\sum_{(z,\rho)\in\cS_\Sigma(\bx)}
			F(z,[\bx]-z)\,p_m(\gamma|K|\rho^d)\,\d\bx,
			\end{align*}
			where the factor ${1 \over (d+1)!}$ accounts for overcounting. By Theorem~\ref{thm:BP_general} the right-hand side equals
			\[
			\frac{\gamma^{d+1}}{d+1}
			\int_{\R^d}\int_0^\infty\int_{\Sigma^{d+1}}
			F(z,[\rho\bu])\,|\cA_\Sigma(\bu)|\,\sigma_\Sigma^{d+1}(\d\bu)\,
			\rho^{d^2-1}p_m(\gamma|K|\rho^d)\,\d\rho\,\d z .
			\]
			Altogether this gives
			\begin{align*}
				\E\sum_{(S,z)\in Y_m}F(z,S-z) &= \lambda_{K,m} \int_{\R^d}  \int_{\Sigma^{d+1}} \int_0^{\infty} F(z,[\rho\bu]) 	f_{\bU,R_m}(\bu,\rho)  \d\rho\,\sigma_\Sigma^{d+1}(\d\bu)\,\d z,
			\end{align*}
			with the intensity
			\[
			\lambda_{K,m} = {\gamma^{d+1} \over d+1} \, {\A(K) \over d!} \,{\Gamma(d+m) \over d\,m!(\gamma |K|)^d} = {\gamma \over d^2 (d+1)}  \binom{d+m-1}{m} \,{\A(K) \over |K|^d}
			\]
			and the density
			\[
			f_{\bU,R_m}(\bu,\rho) = {d! \over \A(K)} |\cA_\Sigma(\bu)|\cdot  {d\,m!(\gamma|K|)^d \over \Gamma(d+m)} \rho^{d^2-1} p_m(\gamma |K| \rho^d) .
			\]
			The product form of $f_{\bU,R_m}$ gives $\bU\indep R_m$, and substituting $v=\gamma|K|\rho^d$ yields
			\[
			\frac{d\,m!(\gamma|K|)^d}{\Gamma(d+m)} \rho^{d^2-1}p_m(\gamma|K|\rho^d)\,\d\rho = \frac{v^{d+m-1}e^{-v}}{\Gamma(d+m)}\,\d v,
			\]
			the density of the $\Gamma(d+m,1)$ distribution. Comparison with the intensity measure in Remark~\ref{rem:PD-mark-distribution} now gives the claimed intensity and $Z_{K,m}\eqd[R_m\bU]$ satisfying (i)--(iii).
			\end{proof}

	Next we turn to the proportion of acute Poisson--Delaunay triangles in the plane.

	\begin{proof}[Proof of Proposition \ref{prop:acute-PD-trinalge}]
		Let $U_0,U_1,U_2\in {\Sigma}$ be i.i.d. random points distributed according to the normalized  surface measure measure
		${\sigma_\Sigma}/{\sigma_\Sigma}({\Sigma})$. Denoting $	\chi(\bu):=\id\{0\in[u_0,u_1,u_2]\}$, applying identity  \eqref{eq:typical-simplex-homogeneous-exp} with $m=0$ gives
		\begin{equation}\label{eq:P-acute-exp}
			\P(0\in Z_K)
			=\frac{\E\big[|{\cA_\Sigma}(\bU)|\chi(\bU)\big]}{\E \big[|{\cA_\Sigma}(\bU)|\big]}.
		\end{equation}
		Fix a generic tuple $\bu\in {\Sigma^3}$ and write $\eps\bu:=(\eps_0u_0,\eps_1u_1,\eps_2u_2)$ for $\eps\in\{\pm1\}^3$. We claim that
		\begin{equation*}
		\sum_{\eps}|{\cA_\Sigma}(\eps\bu)|\chi(\eps\bu) 	={1\over 2}\sum_{\eps}|{\cA_\Sigma}(\eps\bu)|.
		\end{equation*}
		Indeed, we first note that by central symmetry, ${n_\Sigma}$ is an odd function and ${\theta_\Sigma}$ even. Multilinearity of the determinant therefore implies
		\begin{align}\label{eq:A_K_sum_over_signs}
		\sum_{\eps}{\cA_\Sigma}(\eps\bu) = 
		{1 \over	 2} \det \begin{pmatrix} 			2{\theta_\Sigma}(u_0) & 2{\theta_\Sigma}( u_1) & 2{\theta_\Sigma}( u_2) \\ 0 & 0 & 0 
		\end{pmatrix} = 0.
		\end{align}
		Assume now, without loss of generality, that \(\mathbf u\) is counter-clockwise oriented and $\chi(\bu)=1$. Among the eight sign choices for $\eps$, precisely two yield triangles containing the origin, namely $\bu$ and $-\bu$. These are also precisely the two counter-clockwise triples, which by Lemma \ref {lem:planar_sisgns}, is equivalent to ${\cA_\Sigma}(\cdot) \geq 0$. That is, the containing and non-containing choices have opposite signs of ${\cA_\Sigma}(\eps \bu)$, therefore \eqref{eq:A_K_sum_over_signs} implies
		\[
		\sum_{\eps}|{\cA_\Sigma}(\eps\bu)|\chi(\eps\bu) ={1\over 2} \sum_{\eps}|{\cA_\Sigma}(\eps\bu)|.
		\]
		Since the law of $\bU$ is invariant under coordinate-wise sign flips, taking expectations yields
		\[
		\E\big[|{\cA_\Sigma}(\bU)|\chi(\bU)\big]={1\over 2}\E \big[|{\cA_\Sigma}(\bU)|\big],
		\]
		which, in view of \eqref{eq:P-acute-exp}, completes the proof.		
	\end{proof}
	
Finally, we prove the mean signed covering property of $m$-filled simplices.

\begin{proof}[Proof of Proposition \ref{prop:signed-cover}]
	Abbreviate $\varepsilon(T):=\varepsilon(T,0)$ for centered simplices. By Campbell's formula, using Remark \ref{rem:PD-mark-distribution},
	\[
	\E H_m(y)
	=\lambda_{K,m}\int_{\R^d}
	\E\big[\varepsilon(Z_{K,m})\id\{y\in z+Z_{K,m}\}\big]\,\d z
	=\lambda_{K,m}\E\big[\varepsilon(Z_{K,m})|Z_{K,m}|\big]
	\]
	(integrability can be verified by a separate application of Campbell). The functional $T\mapsto\varepsilon(T)|T|$ is $d$-homogeneous, and by the definition \eqref{eq:eps-K} of ${\eps_\Sigma}$,
	\[
	{\varepsilon_\Sigma}(\mathbf u)\,
	|\mathcal D(\mathbf u)|\,|{\mathcal A_\Sigma}(\mathbf u)|
	=\mathcal D(\mathbf u){\mathcal A_\Sigma}(\mathbf u).
	\]
	Hence \eqref{eq:typical-simplex-homogeneous-exp} gives
	\begin{equation}\label{eq:exp-eps-integral}
		\E\big[\varepsilon(Z_{K,m})|Z_{K,m}|\big]
		=\frac{(d+m)d!}{\gamma|K|{\A}(K)}
		\int_{{\Sigma^{d+1}}}
		\cD(\bu){\cA_\Sigma}(\bu){\sigma_\Sigma^{d+1}}(\d\bu).
	\end{equation}
		We compute the latter integral with the help of the Cauchy--Binet formula \cite[Eq.~(3.3)]{DeiftGioev2009}:
	\begin{align*}
			\int_{{\Sigma^{d+1}}}
		\cD(\bu){\cA_\Sigma}(\bu)\,{\sigma_\Sigma^{d+1}}(\d\bu)
		&=
		\frac{d+1}{d!}
		\det\left(
		\int_{{\Sigma}}
		\begin{pmatrix}
				{\theta_\Sigma}(u) &  {\theta_\Sigma}(u) u^T \\ {n_\Sigma}(u) & {n_\Sigma}(u)u^T
			\end{pmatrix}
		\,{\sigma_\Sigma}(\d u)
		\right) \\
		&=\frac{d+1}{d!}
		\det \begin{pmatrix}
			d|K| & * \\ 0 & |K|\,\id_d
		\end{pmatrix} = 	\frac{d(d+1)}{d!}|K|^{d+1},
	\end{align*}		
	where in the last step we used the divergence theorem (in the form of \cite[Eqs.~(3b16)--(3b17)]{Tsirelson2015} for the integrals in the bottom row).
	Plugging this into \eqref{eq:exp-eps-integral},
	we obtain
	\[
	\E\big[\varepsilon(Z_{K,m})|Z_{K,m}|\big]
		=
	\frac{d(d+1)(d+m)|K|^d}{\gamma {\A}(K)}.
	\]
	Substituting into the Campbell identity and using
	\eqref{eq:PD-intensity} gives
	\[
	\E H_m(y)
	=
	\binom{d+m-1}{m}\frac{d+m}{d}
	=
	\binom{d+m}{d},
	\]
	as claimed.
\end{proof}

\subsection{Containment probabilities}\label{subsec:BS-proofs}

The proof of Theorem \ref{thm:containment} relies on the following inequality by Bauer and Schneider (a special case of \cite[Eq.~(17)]{BauerSchneider1995}): Let $K$ and $L$ be convex bodies such that $K$ contains the origin in its interior. Write $\Sigma=\del K$ and denote, for $z \in L$,
\[
d_K(z, \del L) := \max\{\rho \geq 0  \,:\, z+\rho {\Sigma} \subset L\},
\]
which is just the (non-symmetric) $g_K$-distance from $z$ to $\del L$. Then one has
\begin{equation}\label{eq:BS-inequality}
	\int_L d_K(z, \del L)^{d^2} \,\d z \leq \binom{d+d^2}{d}^{-1}|L|^{d+1} \, |K|^{-d},
\end{equation}
and moreover equality holds if and only if $L$ and $K$ are homothetic.

\begin{proof}[Proof of Theorem \ref{thm:containment}]
	We may assume without loss of generality that $0 \in \Int K$.
	Applying 
	Corollary \ref{cor:BP-sphere-functions}, we get
	\begin{align*}
		N(L,K) & = |L|^{-(d+1)}\int_{{L}^{d+1}} \sum_{(z,\rho)\in {\cS_\Sigma}(\bx)} \id\{{\Sigma}(z,\rho) \subset L \} \,\d\bx \\
		&= |L|^{-(d+1)}{\A}(K) \int_{L}\int_0^\infty \rho^{d^2-1}\id\{{\Sigma}(z,\rho) \subset L \}  \,\d\rho\,\d z \\
		&= |L|^{-(d+1)}{\A}(K) \,  {1 \over d^2}\int_{L}  d_K(z ,\del L)^{d^2}\,\d z  \\
		&\leq  {1 \over d^2 \binom{d+d^2}{d}} \, {{\A}(K) \over |K|^d}
	\end{align*}
	by the Bauer--Schneider inequality \eqref{eq:BS-inequality}. Moreover, equality holds if and only if $L$ is homothetic to $K$. 
\end{proof}

\subsection{Mass partitions}

\begin{proof}[Proof of Theorem \ref{thm:cookie-cutters}]
	We first assume that each $\mu_i$ has a smooth Lebesgue density $f_i$. 	Define the smooth map
	\[
	F=(F_0,\ldots,F_d):
	(0,\infty) \times \R^d\longrightarrow[0,1]^{d+1},
	\qquad
	F_i(\rho,z):=\mu_i(z+\rho K).
	\]
	Denote $C_i := \conv A_i$ and note that by by multilinearity of the determinant in \eqref{eq:Delta_d}, the $C_i$ are well-separated. Set
	\begin{align*}
		\cT &=  \{(\rho,z) \in (0,\infty)\times\R^d \;:\, {\Sigma}(z,\rho) \cap A_i \neq \emptyset \,\,\forall 0\leq i\leq d \}, \\
		\widetilde{\cT} &=  \{(\rho,z) \in (0,\infty)\times\R^d \;:\, {\Sigma}(z,\rho) \cap C_i \neq \emptyset \,\,\forall 0\leq i\leq d \} .
	\end{align*}
	Both sets are compact, as $\widetilde{\cT}$ is the $(\rho,z)$-projection of the ${\BP_\Sigma}$-preimage of $C_0\times\cdots\times C_d \subset \cE^+$, which is compact by Proposition \ref{prop:proper}, and $\cT \subset \widetilde{\cT}$ is closed. 
	
	Set \(\Omega=F^{-1}((0,1)^{d+1})\), then \(\Omega\subset \widetilde{\cT}\). Indeed, if $\mu_i(z+\rho K) \in (0,1)$ for all $i$,  each \(C_i\) meets both the interior of \(z+\rho K\) and its exterior, hence by convexity also its boundary. Since $\widetilde{\cT}$ is compact, it follows easily that  \(F|_\Omega:\Omega\to(0,1)^{d+1}\) is proper.
	
	Note that $\det DF=0$ outside $\Omega$, since there some
	component $F_i$ attains an extremum.
	In particular, $\det DF$ has compact support, and 
	the integral degree formula \eqref{eq:deg_integral} with $g\equiv 1$ gives
	\begin{equation*}
		\begin{aligned}
			\deg(F|_\Omega) &= 	\deg(F|_\Omega) \int_{(0,1)^{d+1}}\d x
			=\int_{\Omega}
			\det DF \\ 
			&=\int_{\R^d}\int_0^\infty
			\det DF(\rho,z)\,\d\rho\,\d z.
		\end{aligned}
	\end{equation*}
	To compute the determinant we write
	\[
	F_i(\rho,z) = \int_{z+\rho K} f_i(x) \,\d x = \rho^d \int_K f_i(z+\rho y) \,\d y.
	\]
	Differentiation under the integral sign gives
	\[
	\nabla F_i(\rho,z) = \rho^{d-1} \int_K \begin{pmatrix}  d \cdot f_i(z+\rho y) + \rho \ip{\nabla f_i(z+\rho y),y} \\ \rho \nabla f_i(z+\rho y) 	\end{pmatrix} \,\d y.
	\]
	An application of the divergence theorem, using the form \cite[Eq.~(3b15)]{Tsirelson2015} for the bottom term, and observing that $d\cdot  f_i(z+\rho y)+\rho\ip{\nabla f_i(z+\rho y),y} =\operatorname{div}\big(y \mapsto yf_i(z+\rho y)\big)$, gives
	\[		
	\begin{aligned}
		\nabla F_i(\rho,z)  &= \rho^{d-1} \int_{{\Sigma}} f_i(z+\rho u) \begin{pmatrix} {\theta_\Sigma}(u) \\ {n_\Sigma}(u)  \end{pmatrix} \,{\sigma_\Sigma}(\d u) ,
	\end{aligned}
	\]
	where we used \eqref{eq:Theta-def} for the first component. By multilinearity of the determinant and the definition \eqref{eq:A_K} of ${\cA_\Sigma}$, 
	\begin{equation*}
		\det DF(\rho,z)
		= d!\,\rho^{d^2-1}
		\int_{{\Sigma^{d+1}}}\prod_{i=0}^d f_i(z+\rho u_i){\cA_\Sigma}(\bu)	\,{\sigma_\Sigma^{d+1}}(\d\bu).
	\end{equation*}	
	Whenever \(\prod_i f_i(z+\rho u_i)\neq 0\), we have \(z+\rho u_i\in A_i\) for every \(i\), hence \((\rho,z)\in \cT \). In particular, \(\det DF\) vanishes outside \(\mathcal T\) and well-separation implies $\cD(\bu) =\rho^{-d}\cD(z+\rho\bu)>0$, so
	\[
	{\varepsilon_\Sigma}(\mathbf u)| {\cA_\Sigma}(\mathbf u)|
	={\cA_\Sigma}(\mathbf u)
	\]
	on the support of the integrand.
	Theorem \ref{thm:BP_oriented} therefore yields (note that the BP integrand is bounded and supported in the compact set
	${\BP_\Sigma^{-1}}(A_0\times\cdots\times A_d)$)
	\[
	\begin{aligned}
		\int_{\R^d}\int_0^\infty
		\det DF(\rho,z)\,\d\rho\,\d z
		&= d! \int_{\R^d} \int_0^\infty\int_{{\Sigma^{d+1}}} \prod_{i=0}^{d}f_i(z+\rho u_i)  \rho^{d^2-1}  {\cA_\Sigma}(\bu) \,{\sigma_\Sigma^{d+1}}(\d \bu) \,\d\rho\,\d z \\
		&= \chi(K) \int_{(\R^d)^{d+1}}\prod_{i=0}^d f_i(x_i)\,\d\bx	=\chi(K).
	\end{aligned}
	\]
	Thus $\deg(F|_\Omega) = \chi(K)\neq 0$, hence $F|_\Omega$ is surjective. Moreover, as noted above, $\det DF$ vanishes outside $\cT$, therefore every regular value in $(0,1)^{d+1}$ lies in $F(\cT)$. By Sard's theorem, these are dense and hence compactness of $\cT$ implies $F(\cT)=[0,1]^{d+1}$. This completes the proof assuming smooth densities.
	
	The case of general measures follows by approximation. For each \(i\), choose a sequence of probability measures converging weakly to \(\mu_i\), with smooth densities supported in shrinking neighbourhoods of \(A_i\). For any fixed \(a\in[0,1]^{d+1}\), the preceding case gives a sequence of transversal \({\Sigma}\)-homothets realizing the prescribed fractions for the approximating measures. Since sufficiently small fixed closed neighbourhoods of the \(C_i\) are still well separated, the corresponding parameter set \(\widehat{\mathcal T}\) is compact. Passing to a subsequence, we obtain a limiting homothet which is transversal to the \(A_i\). Moreover, the measure fractions converge by the continuous mapping theorem \cite[Theorem~5.27]{Kallenberg2021}, since every \({\Sigma}\)-homothet has measure zero. This completes the proof.
\end{proof}

\section*{Acknowledgements}
The author was partially funded by DFG grant no.~471212562. VE 253/13-1:
Controlled heat equation with random control set and/or stochastic inhomogeneous diffusivity.

\end{document}